\documentclass[a4paper]{amsart}

\usepackage{fix-cm}
\usepackage[final]{microtype}
\usepackage[dvipsnames,svgnames,x11names,hyperref]{xcolor}
\usepackage{dsfont,url,graphicx,verbatim,amssymb,enumerate,stmaryrd,booktabs,lmodern,mathtools,mathabx,nicefrac}
\SetSymbolFont{stmry}{bold}{U}{stmry}{m}{n}
\usepackage[pagebackref,colorlinks,citecolor=Mahogany,linkcolor=Mahogany,urlcolor=Mahogany,filecolor=Mahogany]{hyperref}
\usepackage[capitalize]{cleveref}
\usepackage[mathscr]{euscript}
\usepackage[margin=1.33in]{geometry}
\usepackage{tikz,tikz-cd}
\usetikzlibrary{matrix,calc,positioning,arrows,decorations.pathreplacing,patterns,arrows,patterns.meta}
\tikzset{
  snake left/.style={
    rounded corners,
    to path={
      let \p1 = (\tikztostart.east),
          \p2 = (\tikztotarget.west),
          \p3 = ($(\p1)!0.5!(\p2)$),
          \n1 = {8pt} 
      in
      (\p1)
      -- (\x1 + \n1, \y1)
      -- (\x1 + \n1, \y3)
      -- (\x2 - \n1, \y3) \tikztonodes
      -- (\x2 - \n1, \y2)
      -- (\p2)
    }
  }
}

\newtheorem{theorem}{Theorem}[section]
\newtheorem*{theorem*}{Theorem}
\newtheorem{lemma}[theorem]{Lemma}

\newtheorem*{corollary*}{Corollary}

\newtheorem{atheorem}{Theorem}

\newtheorem{innercustomgeneric}{\customgenericname}
\providecommand{\customgenericname}{}
\newcommand{\newcustomtheorem}[2]{%
  \newenvironment{#1}[1]
  {%
   \ifdefined\crefalias\crefalias{innercustomgeneric}{#2}\fi
   \renewcommand\customgenericname{#2}%
   \renewcommand\theinnercustomgeneric{##1}%
   \innercustomgeneric
  }
  {\endinnercustomgeneric}%
  \ifdefined\crefname\crefname{#2}{#2}{#2s}\fi
}
\newcustomtheorem{customthm}{Theorem}

\newcustomtheorem{customconj}{Conjecture}
\theoremstyle{definition}

\newtheorem*{definition*}{Definition}

\theoremstyle{remark}

\newtheorem*{example*}{Example}
\newtheorem*{remark*}{Remark}

\newtheorem{remark}[theorem]{Remark}

\renewcommand{\rm}[1]{{\mathrm{#1}}}
\newcommand{\ul}[1]{{\underline{#1}}}
\newcommand{\ol}[1]{{\overline{#1}}}
\newcommand{\ds}[1]{{\mathds{#1}}}
\newcommand{\fr}[1]{{\mathfrak{#1}}}
\newcommand{\bb}[1]{{\mathds{#1}}}

\newcommand{\lra}{\longrightarrow}

\makeatletter
\newcommand{\superimpose}[2]{{%
  \ooalign{%
    \hfil$\m@th#1\@firstoftwo#2$\hfil\cr
    \hfil$\m@th#1\@secondoftwo#2$\hfil\cr
  }%
}}
\makeatother

\newcommand{\PGL}{\rm{PGL}}
\newcommand{\GL}{\rm{GL}}

\newcommand{\C}{\ds{C}}
\newcommand{\R}{\ds{R}}

\newcommand{\SL}{\rm{SL}}

\newcommand{\compactldots}{\mathinner{\ldotp\mkern-2mu\ldotp\mkern-2mu\ldotp}}

\DeclareMathSymbol{\shortminus}{\mathbin}{AMSa}{"39}

\DeclareFontFamily{U}{min}{}
\DeclareFontShape{U}{min}{m}{n}{<-> udmj30}{}

\AtBeginDocument{%
	\def\MR#1{}
}

\title{On the injectivity conjecture of Monod}

\author{Alexander Kupers}
\address{Department of Computer and Mathematical Sciences, University of Toronto Scarborough, 1265 Military Trail, Toronto, ON M1C 1A4, Canada}
\email{a.kupers@utoronto.ca}

\author{Daniil Rudenko}
\address{Department of Mathematics,
University of Chicago,
5734 S. University Avenue, 
Chicago, IL 60637, USA}
\email{rudenkodaniil@uchicago.edu}

\author{Ismael Sierra}
\address{School of Mathematics and Statistics, University of Glasgow, University Place, Glasgow, G12 8QQ, United Kingdom.}
\email{ismael.sierradelrio@glasgow.ac.uk}

\date{\today}

\begin{document}
	
\begin{abstract}In this note we use polylogarithmic cocycles to give a counterexample to Monod's conjecture that the comparison map from bounded continuous cohomology to continuous cohomology is injective.
\end{abstract}
	
\maketitle

\vspace{-.5cm}

\tableofcontents

\vspace{-.5cm}

\section{Introduction}

For a topological group $G$, the homogeneous cochain complex with values in $\bb{R}$ has subcomplexes of continuous and continuous bounded cochains \cite{MonodBook}. The inclusion of the latter into the former induces a comparison map
\[\rm{comp} \colon H^*_\rm{bd,cts}(G;\R) \lra H^*_\rm{cts}(G;\R).\]
Monod asked in \cite[Problem A]{MonodICM} whether for a connected semisimple Lie group $G$ with finite centre, this comparison map is an isomorphism. In \cite{KRS3} we proved that it is a surjection, and in this note we show it is \emph{not} an injection.

\begin{atheorem} \label{thm:monod} The following comparison map is not injective
    \[\rm{comp} \colon H^5_\rm{bd,cts}(\SL_3(\bb{C});\R) \lra H^5_\rm{cts}(\SL_3(\bb{C});\R).\]
\end{atheorem}

The proof will exhibit an explicit cocycle $\varphi$ in a double complex computing $H^5_\rm{bd,cts}(\SL_3(\bb{C});\R)$, which by a spectral sequence argument represents a nonzero cohomology class and lies in the kernel of the comparison map. This cocycle is originally due to Goncharov \cite{Gon95b} and the main novelty of this note is that this cocycle is bounded. This is surprising at first, since it is a sum of terms which are not bounded; in fact, Bucher and Savini write it is ``unbounded'' \cite[p.~3]{BucherSaviniKernels}. We expect that there are many further counterexamples: our proof will exhibit $\varphi$ as a bounded cocycle obtained as a transgression of the product of the unbounded class $t = {\log}{|{-}|}$ on $\C^*$ and a Borel class on $\SL_2(\C)$, and it may be the case that other transgressions of such products behave similarly. We will leave this for future work.

\begin{remark*}Upon finishing the manuscript we learned that a counterexample to Conjecture A was also obtained by Zixiang Zhou with AI tools.\end{remark*}

\subsection*{Use of AI} We acknowledge the use of AI tools for proofreading and for writing code that numerically evaluates polylogarithmic functions, which first led us to believe $\varphi$ is bounded.

\subsection*{Acknowledgments} AK acknowledges the support of the Natural Sciences and Engineering Research Council of Canada (NSERC) [funding reference number 512156 and 512250]. DR was supported by NSF grant DMS-2502729. IS was supported by a Leverhulme Trust Research Project Grant (RPG-2025-092). We would like to thank Nicolas Monod for helpful discussions.

\section{The counterexample} 

\subsection{Continuous and bounded continuous cohomology} We first recall the definitions and basic properties of continuous and bounded continuous cohomology; our references are \cite{MooreIII,MonodBook,AustinMoore,MonodInfinity}.

For a locally compact second countable topological group $G$ there are isomorphisms
\[H^*_\rm{cts}(G;\bb{R}) \cong H^*(A^*(G)) \qquad \text{and} \qquad H^*_\rm{bd,cts}(G;\bb{R}) \cong H^*(A_\rm{bd}^*(G))\]
where for $q \geq 0$ we define
\[A^q(G) \coloneq L^0(G^{q+1})^G \qquad \text{and} \qquad A^q_\rm{bd}(G) \coloneq L^\infty(G^{q+1})^G,\]
in terms of (equivalence classes of) Borel and essentially bounded Borel real-valued functions $G^{q+1} \to \R$ with respect to the Haar measure, that are $G$-invariant for the diagonal right action $g \cdot (g_0,\compactldots,g_q) = (g^{-1}g_0,\compactldots,g^{-1}g_q)$. In both cases the differential is the homogeneous bar differential
\[(\delta f)(g_0,\compactldots,g_{q+1}) = \sum_{i=0}^{q+1} (-1)^i f(g_0,\compactldots,\widehat{g}_i,\compactldots,g_{q+1}).\]
Under these identifications, the comparison map is induced by the map of cochain complexes $A^*_\rm{bd}(G) \to A^*(G)$.

\subsubsection{Shapiro's lemma}
More generally, we can take coefficients in certain modules. We will not use the most general ones, only those of the form $L^0(X)$ and $L^\infty(X)$ for $X$ a standard Borel space with a Borel $G$-action and quasi-invariant $\sigma$-finite measure, or small variations thereof. The resulting cochain complexes are isomorphic to those with entries
\[A^q(G,X) \coloneq L^0(G^{q+1} \times X)^G \qquad \text{and} \qquad A^q_\rm{bd}(G,X) \coloneq L^\infty(G^{q+1} \times X)^G.\]
A particular example is the case where $X$ is a homogeneous space $G/H$ with $H$ closed: then we have Shapiro isomorphisms
\[H^*(A^*(G,G/H)) \cong H^*_\rm{cts}(H;\R) \quad \text{and} \quad H^*(A^*_\rm{bd}(G,G/H)) \cong H^*_\rm{bd,cts}(H;\R)\]
that are compatible with the comparison maps.

\subsubsection{Bicomplexes from actions} We may also form bicomplexes with $p \geq -1$ and $q \geq 0$
\[\widetilde{A}^{p,q}(G,Y) \coloneq L^0_\rm{alt}(G^{q+1} \times Y^{p+1})^G \qquad \text{and} \qquad \widetilde{A}^{p,q}_\rm{bd}(G,Y) \coloneq L^\infty_\rm{alt}(G^{q+1} \times Y^{p+1})^G,\]
where the action is once more diagonal (on both $G$ and $Y$ terms) and we take functions that are alternating in the $Y$ terms. It has a differential $d$ given by the alternating sum in the $Y$-direction and a differential $\delta$ given by the alternating sum in the $G$-direction. We construct total complexes from bicomplexes using the differential $D = d + (-1)^p\delta$.

The column $p=-1$ recovers the cochain complexes $A^*(G)$ and $A^*_\rm{bd}(G)$. Moreover, fixing $q$ the rows are acyclic: it suffices to prove this before alternation since alternating gives a summand of cochain complexes (see e.g.~\cite[p.~2]{BucherSaviniMeasurable}), then we may use $L^0(G \times X)^G \cong L^0(X)$ and $L^\infty(G \times X)^G \cong L^\infty(X)$ and use \cite[Lemma 2.4]{MonodInfinity} \cite[Theorem 7.5.3]{MonodBook}. So if we let $A^{*,*}(G,Y)$ and $A^{*,*}_\rm{bd}(G,Y)$ be the subcomplexes where $p \geq 0$ and $q \geq 0$, the differential to the $p={-1}$ column induces isomorphisms
\[H^*(\rm{Tot}^*A(G,Y)) \cong H^*_\rm{cts}(G;\R) \quad \text{and} \quad H^*(\rm{Tot}^*A_\rm{bd}(G,Y)) \cong H^*_\rm{bd,cts}(G;\R).\]
Again, more generally, we can take coefficients in certain modules. This leads us to define with $p \geq -1$ and $q \geq 0$
\[\widetilde{A}^{p,q}(G,Y,Y) \coloneq L^0_\rm{alt}(G^{q+1} \times Y\times Y^{p+1})^G \quad \text{and} \quad \widetilde{A}^{p,q}_\rm{bd}(G,Y,Y) \coloneq L^\infty_\rm{alt}(G^{q+1} \times Y \times Y^{p+1})^G,\] 
that have a differential $d$ given by the alternating sum in the right $Y$-direction, a differential $\delta$ given by the alternating sum in the $G$-direction, and the middle copy of $Y$ is not involved in either differential nor the alternating condition. Once again their rows are acyclic, and if $Y = G/H$ the total complexes of the bicomplex where $p \geq 0$ and $q \geq 0$ compute, using Shapiro's lemma, $H^*_\rm{cts}(H;\R)$ and $H^*_\rm{bd,cts}(H;\R)$.

\subsection{The argument} It is a straightforward computation using the van Est isomorphism that $\dim\,H^5_\rm{cts}(\SL_3(\C);\R) = 1$. Thus it suffices to prove the following:

\begin{theorem}$\dim H^5_\rm{bd,cts}(\SL_3(\C);\R) \geq 2$.
\end{theorem}

To do so, we take $G=\SL_3(\bb{C})$ and $Y = \C P^2$ and consider the total cochain complex
\[\rm{Tot}^*A_\rm{bd}(G,Y)\]
which computes $H^*_\rm{bd,cts}(\SL_3(\C);\R)$. We will filter it by its columns $p$ to obtain a spectral sequence. 

On its $E^1$-page, we get the cohomology of columns that are summands of the cohomology of $A^*_\rm{bd}(G,Y^{p+1})$, given by the image of the alternating map. Since we are working with measurable functions, we may restrict to conull subsets $Y^{(p+1)} \subseteq Y^{p+1}$ of $p+1$ lines in general position. For $p \leq 3$ these are homogeneous spaces: the action of $\SL_3(\C)$ on $Y^{(p+1)}$ is transitive. Denote the stabilisers by $P_0,P_1,P_2,P_3$. Up to isomorphism we have:
\begin{enumerate}
    \item $P_0$ fits into an extension $\C^2 \to P_0 \to S(\C^* \times \GL_2(\C))$, 
    \item $P_1$ fits into an extension $\C^2 \to P_1 \to S(\C^* \times \C^* \times \C^*)$,
    \item $P_2$ is isomorphic to $S(\C^* \times \C^* \times \C^*)$, \item $P_3$ is finite.
\end{enumerate}
Note that $P_1,P_2,P_3$ are all amenable and thus have trivial continuous bounded cohomology in positive degrees \cite[Corollary 7.5.11]{MonodBook} and the alternating summand of their continuous bounded cohomology also vanishes in degree $0$. Similarly, amenability of the kernels implies that $P_0 \to S(\C^* \times \GL_2(\C)) \to \PGL_2(\C)$ induces an isomorphism on bounded continuous cohomology \cite[Corollary 8.5.2]{MonodBook}. By \cite[Theorem 5]{BucherSavini} (and the references of that paper), the comparison map from bounded continuous cohomology to continuous cohomology for $\PGL_2(\C)$ is an isomorphism in degree $\leq 4$.

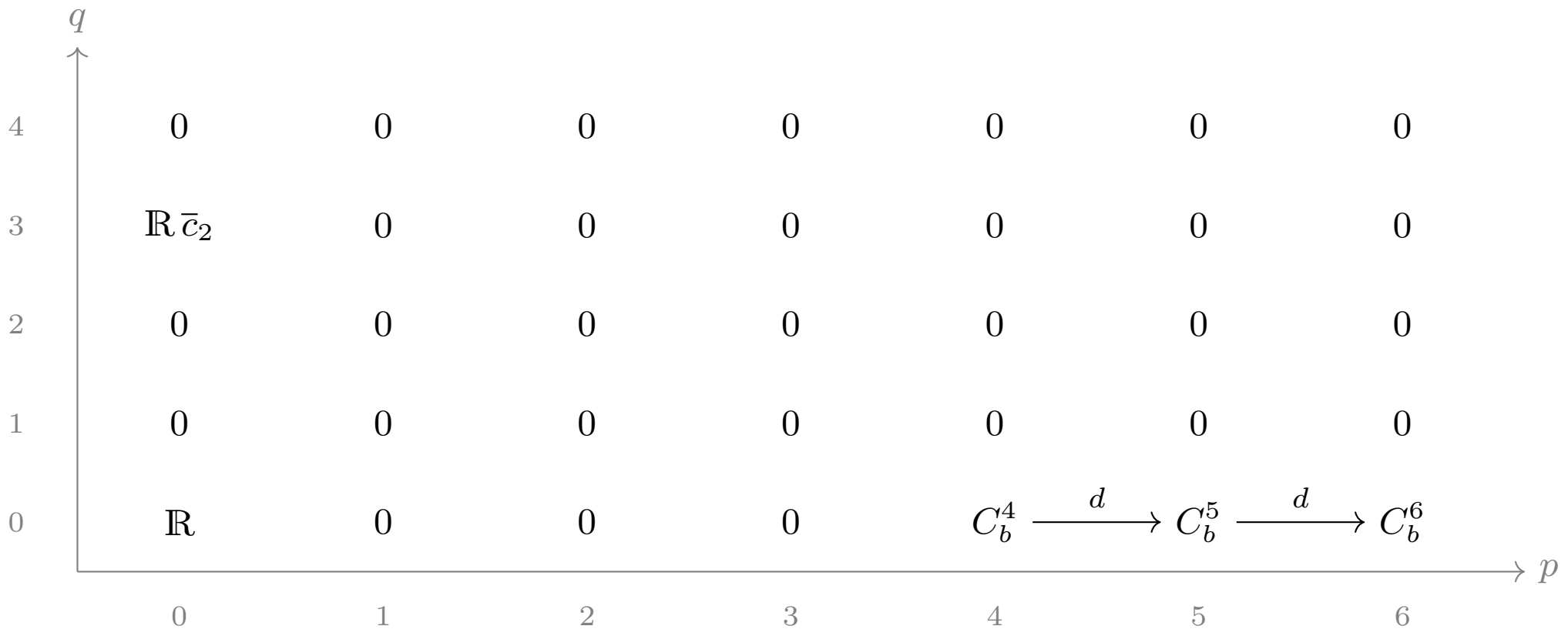
\begin{figure}
\begin{tikzpicture}[x=1.75cm,y=0.85cm,font=\small]
\draw[->,gray] (-0.5,-0.5)--(6.6,-0.5) node[right]{$p$};
\draw[->,gray] (-0.5,-0.5)--(-0.5,4.8) node[above]{$q$};
\foreach \p in {0,...,6} \node[gray] at (\p,-0.95) {\scriptsize$\p$};
\foreach \q in {0,...,4} \node[gray] at (-0.8,\q) {\scriptsize$\q$};
\node (a00) at (0,0) {$\R$}; \node (a01) at (0,1) {$0$}; \node at (0,2) {$0$};
\node (a03) at (0,3) {$\R\,\ol{c}_2$}; \node (a04) at (0,4) {$0$};
\node (a10) at (1,0) {$0$}; \node (a11) at (1,1) {$0$}; \node (a12) at (1,2) {$0$}; \node at (1,3) {$0$}; \node at (1,4) {$0$};
\node (a20) at (2,0) {$0$}; \node at (2,1) {$0$}; \node (a22) at (2,2) {$0$}; \node at (2,3) {$0$}; \node at (2,4) {$0$};
\node (a30) at (3,0) {$0$}; \node (a40) at (4,0) {$C^4_b$}; \node (a50) at (5,0) {$C^5_b$}; \node (a60) at (6,0) {$C^6_b$};
\foreach \p in {3,...,6} \foreach \q in {1,...,4} \node at (\p,\q) {$0$};
\draw[->] (a40)--(a50) node[midway,above]{\scriptsize$d$};
\draw[->] (a50)--(a60) node[midway,above]{\scriptsize$d$};
\end{tikzpicture}
\caption{The $E^1$-page of the ``bounded continuous cohomology spectral sequence'' converging to $H^{p+q}_\rm{bd,cts}(\SL_3(\C);\R)$.}\label{fig:bd-cts-ss} \end{figure}

On the other hand, the action of $G$ on $Y^{(p+1)}$ for $p>3$ has finite stabiliser and thus the cohomology is concentrated in degree $0$ given by $C^p_b = L^\infty_\rm{alt}(Y^{p+1})^G$. Thus the $E^1$-page of the spectral sequence obtained by filtering $\rm{Tot}^*A_\rm{bd}(G,Y)$ by columns is given in \cref{fig:bd-cts-ss}. We now make the following claim: there exist two linearly independent classes $[\ol{c}_3]$ and $[\varphi]$ in $H^5(C^*_b)$. It shows $H^5_\rm{bd,cts}(\SL_3(\C);\R)$ is at least two-dimensional, and to conclude the proof note that the only possible nonzero differential is a .

We have already constructed a cocycle representative for $[\ol{c}_3]$ in \cite{KRS2,KRS3} in terms of a cluster Grassmannian polylogarithm, proved that it is alternating, bounded, not a coboundary, and complex conjugation acts on it by $+1$. It will be sufficient to construct $\varphi$, and prove that it is bounded, not a coboundary, and complex conjugation acts on it by $-1$. This is the content of the next section. In fact, it follows that $[\varphi]$ lies in the kernel of the comparison map, rather than some nonzero linear combination of $[\ol{c}_3]$ and $[\varphi]$.

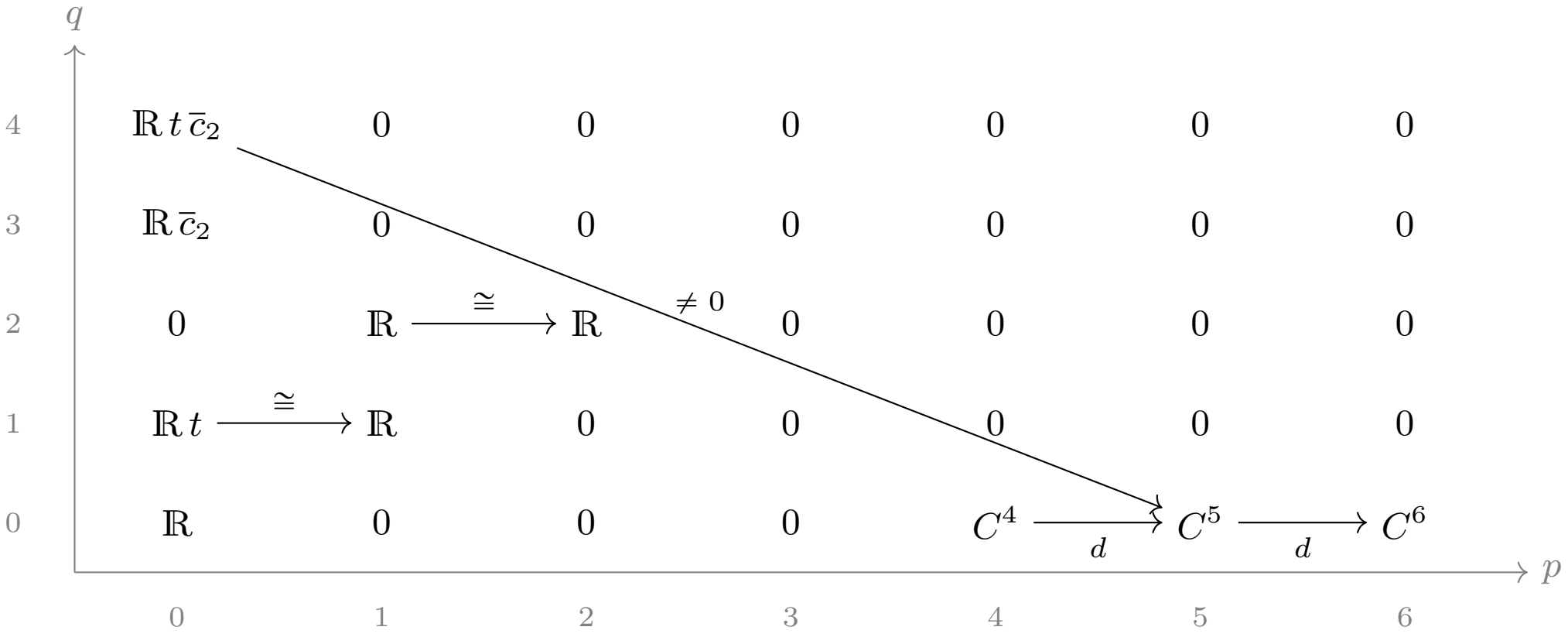
\begin{figure}
\begin{tikzpicture}[x=1.75cm,y=0.85cm,font=\small]
\draw[->,gray] (-0.5,-0.5)--(6.6,-0.5) node[right]{$p$};
\draw[->,gray] (-0.5,-0.5)--(-0.5,4.8) node[above]{$q$};
\foreach \p in {0,...,6} \node[gray] at (\p,-0.95) {\scriptsize$\p$};
\foreach \q in {0,...,4} \node[gray] at (-0.8,\q) {\scriptsize$\q$};
\node (a00) at (0,0) {$\R$}; \node (a01) at (0,1) {$\R\,t$}; \node at (0,2) {$0$};
\node (a03) at (0,3) {$\R\,\ol{c}_2$}; \node (a04) at (0,4) {$\R\,t\,\ol{c}_2$};
\node at (1,0) {$0$}; \node (a11) at (1,1) {$\R$}; \node (a12) at (1,2) {$\R$}; \node at (1,3) {$0$}; \node at (1,4) {$0$};
\node at (2,0) {$0$}; \node at (2,1) {$0$}; \node (a22) at (2,2) {$\R$}; \node at (2,3) {$0$}; \node at (2,4) {$0$};
\node at (3,0) {$0$}; \node (a40) at (4,0) {$C^4$}; \node (a50) at (5,0) {$C^5$}; \node (a60) at (6,0) {$C^6$};
\foreach \p in {3,...,6} \foreach \q in {1,...,4} \node at (\p,\q) {$0$};
\draw[->] (a12)--(a22) node[midway,above]{\scriptsize$\cong$};
\draw[->] (a01)--(a11) node[midway,above]{\scriptsize$\cong$};
\draw[->] (a40)--(a50) node[midway,below]{\scriptsize$d$};
\draw[->] (a50)--(a60) node[midway,below]{\scriptsize$d$};
\draw[->] (a04)--(a50) node[midway,above]{\scriptsize$\neq 0$};
\end{tikzpicture}\caption{The $E^1$-page of the ``continuous cohomology spectral sequence'' converging to $H^{p+q}_\rm{cts}(\SL_3(\C);\R)$.}\label{fig:cts-ss} \end{figure}

\begin{remark}Taking $\rm{Tot}^*A(G,Y)$ instead of $\rm{Tot}^*A_\rm{bd}(G,Y)$, the $E^1$-page of the resulting spectral sequence is given in \cref{fig:cts-ss}. The $d^1$-differentials and $d^5$-differentials indicated are due to Goncharov \cite[Figure 9.1]{Gon95b}, who also claims $d^5(t\ol{c}_2) = \varphi$ up to a nonzero constant. The counterexample in this paper was discovered by observing that the domain of this differential vanishes in the bounded continuous cohomology spectral sequence and hence if $\varphi$ were to be bounded, Monod's injectivity conjecture would be false.
\end{remark}

\section{Goncharov's cocycle}
Let $\rm{D}$ denote the Bloch--Wigner dilogarithm. We will extend it to 4-tuple of points in $\C P^1$ in general position by evaluating it on their cross-ratio. We further extend it to 4-tuple of vectors in general position in $\C^2$ by taking their spans. Let us consider the following measurable $\bb{R}$-valued function on $5$-tuples of nonzero vectors in $\bb{C}^3$
\begin{align*} \psi \colon (\bb{C}^3-\{0\})^5 &\lra \bb{R} \\
(v_0,\compactldots,v_4) &\longmapsto \rm{Alt}_5 \Big(\rm{D}(v_0|v_1,v_2,v_3,v_4) \log|{\det(v_0,v_1,v_2)}|\Big).\end{align*} 
Here $(v_0|v_1,v_2,v_3,v_4)$ denotes the projection of the four lines spanned by $v_1,\compactldots,v_4$ away from the line spanned by $v_0$, which gives a well-defined 4-tuples of lines in $\C P^1$ up to projective transformation, and the (unnormalised) alternation operation is given by $\rm{Alt}_5(f)(x_0,\compactldots,x_4) = \sum_{\sigma \in \fr{S}_5} (-1)^\sigma f(x_{\sigma(0)},\compactldots,x_{\sigma(4)})$. By construction $\psi$ is $\SL_3(\C)$-invariant and alternating. It is useful to observe that the fact that $\rm{D}$ is alternating implies we have
\begin{equation}\label{eqn:psi-explicit} \psi(v_0,\compactldots,v_4) = 4\sum_{i=0}^4 (-1)^i \rm{D}(v_i|v_0,\compactldots,\widehat{v}_i,\compactldots,v_4) \left(\sum_{(i_1<i_2<i_3)\ni i} {\log}|{\det(v_{i_1},v_{i_2},v_{i_3})}|\right).\end{equation}

\begin{remark}
    For a given tuple $(v_0,\dots,v_4)$ we can let $C \coloneq \sum_{i_1< i_2<i_3} \log|\det(v_{i_1},v_{i_2},v_{i_3})|$. Then, \eqref{eqn:psi-explicit} is equivalent to $ \psi(v_0,\compactldots,v_4)$ being equal to 
    \begin{align*}
        4\sum_{i=0}^4 (-1)^i \rm{D}(v_i|v_0,\compactldots,\widehat{v}_i,\compactldots,v_4) \left(C-\sum_{(i_1<i_2<i_3) \not \ni i} {\log}|{\det(v_{i_1},v_{i_2},v_{i_3})}|\right) \\
        =-4\sum_{i=0}^4 (-1)^i \rm{D}(v_i|v_0,\compactldots,\widehat{v}_i,\compactldots,v_4) \left(\sum_{(i_1<i_2<i_3) \not \ni i} {\log}|{\det(v_{i_1},v_{i_2},v_{i_3})}|\right),
    \end{align*}
    using the dual of the 5-term relation to say that $\sum_{i=0}^4 (-1)^i \rm{D}(v_i|v_0,\compactldots,\widehat{v}_i,\compactldots,v_4)=0$. This expression agrees, up to a constant, with the cocycle $\smash{f^{(1)}_3}$ of \cite[(3.5), p.~266]{Gon95b}. 
\end{remark}

The measurable $\R$-valued function
\begin{align*}d \psi \colon (\bb{C}^3\setminus\{0\})^6 &\lra \bb{R} \\
(v_0,\compactldots,v_5) &\longmapsto \sum_{i=0}^5 (-1)^i \psi(v_0,\compactldots,\widehat{v}_i,\compactldots,v_5)\end{align*}
is not only $\SL_3(\C)$-invariant and alternating, but also invariant under scaling the vectors by the previous remark and \cite[Proposition 3.9]{Gon95b}. Thus it descends to an $\SL_3(\C)$-invariant alternating measurable function (it is not defined on the null set of 6-tuples not in general position) 
\[\varphi \colon (\bb{C}P^2)^6 \lra \bb{R}.\]

\begin{theorem}\label{thm:varphi}\,
    \begin{enumerate}[(i)]
        \item \label{enum:varphi-i} Complex conjugation acts by $-1$ on $\varphi$.
        \item \label{enum:varphi-ii} The function $\varphi$ represents a nonzero class in $H^5(C^\bullet)$ where $C^p = L^0_\rm{alt}(Y^{p+1})^G = \ker(\delta \colon A^{p,0}(G,Y) \to A^{p,1}(G,Y))$ with differential induced by $d$.
        \item \label{enum:varphi-iii} The function $\varphi$ is bounded.
    \end{enumerate}
\end{theorem}

The proof of this theorem will take up the remainder of this section. For part \eqref{enum:varphi-i}, we use that because $\rm{D}(\ol{z}) = -\rm{D}(z)$ (e.g.~by \cite[3.II]{Zagier}), complex conjugation acts by $-1$ on $\psi$ and hence also on $\varphi$.

\medskip

We now prove part \eqref{enum:varphi-ii}. The strategy is to use that by construction $\varphi$ admits a primitive $\psi$ when pulled back from lines to vectors, and to construct a secondary class which records to what extent this primitive does not descend from vectors to lines. 

\smallskip

Recall that $G = \SL_3(\C)$ and $Y = \C P^2$. We will need three constructions of cochain complexes:
\begin{enumerate}[\noindent (1)]
\item Take $X \coloneqq \C^3\setminus\{0\}$ and $\pi \colon X \to Y$ denote the projection, then pullback along $\pi$ induces a map of bicomplexes
\[\pi^* \colon A^{*,*}(G,Y) \lra A^{*,*}(G,X).\]
\item For $\mu \in \C^*$ there is map 
\[\Delta_\mu \colon A^{*,*}(G,X) \lra \widetilde{A}^{*-1,*}(G,X,X)\]
given by taking $y \in A^{p,q}(G,X)$ to the element $\Delta_\mu(y) \in \widetilde{A}^{p-1,q}(G,X,X)$ given by (writing $\ul{g} = (g_0,\ldots,g_q)$ for brevity)
\[(\Delta_\mu y)(\ul{g};v;v_0,\compactldots,v_{p-1}) = y(\ul{g};\mu v,v_0,\compactldots,v_{p-1})-y(\ul{g};v,v_0,\compactldots,v_{p-1}).\]
We verify it is a map of bicomplexes up to a sign. On the one hand, it is clear that $\Delta_\mu \delta = \delta \Delta_\mu$ where $\delta$ is the differential in the $G$ direction. On the other hand, $\Delta_\mu d = -d \Delta_\mu$ follows since the term for $i=0$ in $df(\ul{g};v_0,\ldots,v_{p+1}) = \sum_{i=0}^{p+1} (-1)^i f(\ul{g};v_0,\compactldots,\widehat{v}_i,\compactldots,v_{p+1})$ does not depend on $v_0$ and hence is annihilated by $\Delta_\mu$, while the remaining terms give $d \Delta_\mu$ up to a minus sign. Incorporating the degree shift in the $G$ direction, the differentials on total complexes thus satisfy $\Delta_\mu D = -\Delta_\mu \widetilde{D}$.
\item Finally there is a short exact sequence of complexes
\[0 \lra \rm{Tot}^*A(G,X,X) \lra \rm{Tot}^* \widetilde{A}(G,X,X) \lra A^*(G,X)[1] \lra 0\] 
where the middle term is acyclic, and thus we get a connecting homomorphism that is an isomorphism (there is no degree shift since $+1$ from the connecting homomorphism cancels a $-1$ in the right isomorphism)
\[\partial \colon H^{*}(A^*(G,X))\overset{\cong}\lra H^*(\rm{Tot}\,A(G,X,X)).\]
\end{enumerate}

\begin{lemma}Suppose that $f \in A^{5,0}(G,Y)$ has the property that $\pi^* f = dh$ for some $h \in A^{4,0}(G,X)$ satisfying $\delta h = 0$.
 \begin{enumerate}
     \item \label{enum:sec-1} For $\mu \in \bb{C}^*$, there is a class $[\rm{sec}_\mu(f)] \in H^3_\rm{cts}(\SL_2(\C);\R)$ which is independent of $h$.
     \item \label{enum:sec-2} For $f = \varphi$ and $|\mu| \neq 1$, $[\rm{sec}_\mu(\varphi)]$ is a nonzero multiple of the nonzero class $[\ol{c}_2]$.
 \end{enumerate}
\end{lemma}

\begin{proof}
Let us consider the element $\Delta_\mu(h) \in \widetilde{A}^{3,0}(G,X,X)$. Because $\Delta_\mu$ annihilates $\pi^*$ it is a cocycle, and it lies in the subcomplex $\rm{Tot}^* A(G,X,X) \subseteq \smash{\rm{Tot}^* \widetilde{A}(G,X,X)}$. Thus, we may take its cohomology class $[\Delta_\mu(h)] \in H^3(\rm{Tot}\,A(G,X,X))$ and we may define
\[[\rm{sec}_\mu(f)] \coloneq \partial^{-1}([\Delta_\mu(h)]) \in H^3_\rm{cts}(\SL_2(\C);\R).\]
It remains to see that this does not depend on $h$. It suffices to prove that if $Du = 0$ for $u \in A^{4,0}(G,X)$, where $D$ denotes the total differential, then $\partial^{-1}[\Delta_\mu(u)] = 0$. To do this, we use that the short exact sequence in (3) above tells us how to compute $\partial^{-1}(z)$ for a cocycle $z \in \rm{Tot}^3\,A(G,X,X)$: one needs to find $x \in \rm{Tot}^2\,\widetilde{A}(G,X,X)$ so that $z=\widetilde{D} x$ and take its component in $\widetilde{A}^{-1,3}(G,X,X)$. Since $H^4_\rm{cts}(\rm{SL}_3(\C);\R) = 0$ we have that $u = Dy$ for $y \in \rm{Tot}^3\,A(G,X)$ and we can take $x = -\Delta_\mu(y)$. Note that the $(0,3)$-component $y^{0,3}$ of $y$ is a cocycle in $A^*(G,X)$ so its class is a multiple of the image of $\ol{c}_2$ under the isomorphism $H^3_\rm{cts}(\SL_2(\C);\R) \cong H^3_\rm{cts}(P'_0;\R) \cong H^3(A(G,X))$ for $P'_0 \cong \C^2 \rtimes \SL_2(\C)$ the stabiliser of a vector, so it is cohomologous to a multiple of $(g_0,g_1,g_2,g_3;v) \mapsto D(v|g_0w,g_1w,g_2w,g_3w)$ where $w$ is a nonzero vector. The $(-1,3)$-component of $\Delta_\mu(y)$ is thus cohomologous to a multiple of
\[(g_0,g_1,g_2,g_3;v) \longmapsto \rm{D}(\mu v|g_0w,g_1w,g_2w,g_3w)-\rm{D}(v|g_0w,g_1w,g_2w,g_3w),\]
which vanishes since $\rm{D}$ only depends on the lines spanned by vectors. This completes the proof of \eqref{enum:sec-1}.

\smallskip

We next prove \eqref{enum:sec-2}. Abbreviating $\rm{D}_i \coloneq \rm{D}(v_i|v_0,\compactldots,\widehat{v}_i,\compactldots,v_4)$, using \eqref{eqn:psi-explicit} we compute that 
\[\Delta_\mu(\psi)= 24\,{\log}{|\mu|}\,\rm{D}_0+12\,{\log}{|\mu|}\,\sum_{i=1}^4 (-1)^i \rm{D}_i = 12\,{\log}{|\mu|}\,\rm{D}_0\] 
where the second equality uses the dual to the 5-term equation for the Bloch--Wigner dilogarithm. That is, we have
\[\Delta_\mu(\psi)(v_0;v_1,\ldots,v_4) = 12\,{\log}{|\mu|}\,\rm{D}(v_0|v_1,\compactldots,v_4).\]
Fixing a nonzero vector $w$, we can take $x = \sum_{i=0}^3 x^{i-1,3-i}$ to have components
\[x^{i-1,3-i}(g_0,\compactldots,g_{3-i};v;v_0,\compactldots,v_{i-1}) = (-1)^i 12\,{\log}{|\mu|}\, \rm{D}(v|v_0,\compactldots,v_{i-1},g_0w,\compactldots,g_{3-i}w).\]
Its component in the $-1$ column is given by
\[(g_0,\compactldots,g_3;v) \longmapsto 12\,{\log}{|\mu|}\,\rm{D}(v|g_0w,\compactldots,g_3w)\] 
and under the Shapiro isomorphism this corresponds to a nonzero multiple of the Borel class $\ol{c}_2$ in $H^3_\rm{cts}(\SL_2(\C);\R)$ as long as ${\log}{|\mu|} \neq 0$.
\end{proof}
To complete the proof of part \eqref{enum:varphi-ii}, note that if $\varphi = dg$ in $C^\bullet$ (it is automatically true that $\delta g = 0$) then we may take $h = \pi^* g$ and since $\Delta_\mu$ annihilates $\pi^*$ we would get $[\rm{sec}_\mu(\varphi)] = 0$.

\medskip

Now let us prove part \eqref{enum:varphi-iii}. Let us denote by $C_6(3)$ the set of $\rm{PGL}_3(\bb{C})$-orbits of 6-tuples of lines in general position in $\bb{C}^3$. We claim that $\varphi \colon C_6(\bb{P}^2) \to \bb{R}$ factors as the composition
\[C_6(\bb{P}^2) \xrightarrow{\Phi} B_3(\bb{C}) \xrightarrow{\delta}  B_2(\bb{C}) \otimes \bb{C}^\times \xrightarrow{\rm{D} \otimes \log|\;|} \bb{R} \otimes \bb{R} \xrightarrow{\rm{mult}}  \bb{R},\]
where $\delta$ is the cobracket given by $\{z\}_3 \longmapsto \{z\}_2 \otimes z$ and $\Phi$ is given by 
\[(\ell_0,\ldots,\ell_5) \longmapsto 
\frac{2}{15}\operatorname{Alt}_6
\left\{
\frac{
\Delta(\ell_0,\ell_1,\ell_3)\Delta(\ell_1,\ell_2,\ell_4)\Delta(\ell_2,\ell_0,\ell_5)
}{
\Delta(\ell_0,\ell_1,\ell_4)\Delta(\ell_1,\ell_2,\ell_5)\Delta(\ell_2,\ell_0,\ell_3)
}
\right\}_3 \in B_3(\C).
\] 
Here $\Delta(\ell_i,\ell_j,\ell_k) = \det(v_i,v_j,v_k)$ for $v_i$ spanning $\ell_i$, and as long as we take the same vector $v_i$ for each appearance of $\ell_i$ in the above formula, the result is independent of the choice of this vector. Indeed, this factorisation follows from \cite[Appendix A1]{Siddiqui2010}, where $\Phi$ is called $f_2^3$, and the factor 2 in the fraction $\frac{2}{15}$ above comes from the factor $\frac{1}{2}$ in the definition of $f_1^3$ in Loc. cit. which is not present in our definition of $\psi$. 

In particular, for a given configuration $(\ell_0,\dots,\ell_5)$, 
\[\varphi(\ell_0,\dots,\ell_5)= \frac{2}{15}\sum_{\rho \in \fr{S}_6} (-1)^\rho \rm{D}(z_\rho) \log|z_\rho|,
\] 
where $z_\rho \coloneq \frac{\Delta(\ell_{\rho(0)},\ell_{\rho(1)},\ell_{\rho(3)})\Delta(\ell_{\rho(1)},\ell_{\rho(2)},\ell_{\rho(4)})\Delta(\ell_{\rho(2)},\ell_{\rho(0)},\ell_{\rho(5)})
}{
\Delta(\ell_{\rho(0)},\ell_{\rho(1)},\ell_{\rho(4)})\Delta(\ell_{\rho(1)},\ell_{\rho(2)},\ell_{\rho(5)})\Delta(\ell_{\rho(2)},\ell_{\rho(0)},\ell_{\rho(3)})
} \in \bb{C}
$ depends on $\rho$ and the configuration. Thus, it suffices to show: 

\begin{lemma}
    The function on $\C$ given by $\rm{D}(z) \log|z|$ on $\C^\times$ and by $0$ on $0$, is continuous and bounded. 
\end{lemma}

\begin{proof}
    $D$ is a continuous function on $\bb{C}$, see \cite[Section 3]{Zagier} and $\log|{-}|$ is continuous on $\bb{C} \setminus \{0\}$. Moreover, we have that $|\rm{D}(z)|=\mathcal{O}(|z| \log|z|)$ as $z \to 0$, hence $\lim_{z \to 0} \rm{D}(z) \log|z|=0$ exists, so the function extends continuously to $0$. Since $\rm{D}(\tfrac{1}{z})=-\rm{D}(z)$ and $\log|\frac{1}{z}|=-\log|z|$  for $z \in \bb{C}^\times$ then $\rm{D}(z) \log|z|= \rm{D}(\tfrac{1}{z}) \log|\tfrac{1}{z}|$ for $z \in \bb{C}^\times$, hence $\lim_{z \to \infty} \rm{D}(z) \log|z|=0$ too, proving boundedness. 
\end{proof}

\bibliographystyle{amsalpha}
\bibliography{./refs}

\providecommand{\bysame}{\leavevmode\hbox to3em{\hrulefill}\thinspace}
\providecommand{\MR}{\relax\ifhmode\unskip\space\fi MR }
\providecommand{\MRhref}[2]{%
  \href{http://www.ams.org/mathscinet-getitem?mr=#1}{#2}
}
\providecommand{\href}[2]{#2}
\begin{thebibliography}{KRS26b}

\bibitem[AM13]{AustinMoore}
T.~Austin and C.~C. Moore, \emph{Continuity properties of measurable group
  cohomology}, Math. Ann. \textbf{356} (2013), no.~3, 885--937. \MR{3063901}

\bibitem[BS23]{BucherSaviniMeasurable}
M.~Bucher and A.~Savini, \emph{Alternating cochains on {F}urstenberg boundaries
  and measurable cohomology}, 2023, arXiv:2306.17294.

\bibitem[BS25a]{BucherSavini}
\bysame, \emph{Continuous cochains on {F}urstenberg boundaries and injectivity
  of the comparison map}, 2025, arXiv:2510.05333.

\bibitem[BS25b]{BucherSaviniKernels}
\bysame, \emph{Kernels in measurable cohomology for transitive actions}, Geom.
  Dedicata \textbf{219} (2025), no.~3, Paper No. 45, 18. \MR{4898016}

\bibitem[Gon95]{Gon95b}
A.~Goncharov, \emph{Geometry of configurations, polylogarithms, and motivic
  cohomology}, Adv. Math. \textbf{114} (1995), no.~2, 197--318. \MR{1348706}

\bibitem[KRS26a]{KRS2}
A.~Kupers, D.~Rudenko, and I.~Sierra, \emph{Mixed {T}ate motives over number
  fields}, 2026, arXiv:2608.26392.

\bibitem[KRS26b]{KRS3}
\bysame, \emph{On the surjectivity conjectures of {D}upont and {M}onod}, 2026,
  arXiv:2609.03963.

\bibitem[Mon01]{MonodBook}
N.~Monod, \emph{Continuous bounded cohomology of locally compact groups},
  Lecture Notes in Mathematics, vol. 1758, Springer-Verlag, Berlin, 2001.
  \MR{1840942}

\bibitem[Mon06]{MonodICM}
\bysame, \emph{An invitation to bounded cohomology}, International {C}ongress
  of {M}athematicians. {V}ol. {II}, Eur. Math. Soc., Z\"{u}rich, 2006,
  pp.~1183--1211. \MR{2275641}

\bibitem[Mon22]{MonodInfinity}
\bysame, \emph{The cohomology of semi-simple {L}ie groups, viewed from
  infinity}, Trans. Amer. Math. Soc. Ser. B \textbf{9} (2022), 144--159.
  \MR{4386777}

\bibitem[Moo76]{MooreIII}
C.~C. Moore, \emph{Group extensions and cohomology for locally compact groups.
  {III}}, Trans. Amer. Math. Soc. \textbf{221} (1976), no.~1, 1--33.
  \MR{414775}

\bibitem[Sid10]{Siddiqui2010}
R.~Siddiqui, \emph{Configuration complexes and tangential and infinitesimal
  versions of polylogarithmic complexes}, {Ph.D.} thesis, Durham University,
  2010.

\bibitem[Zag07]{Zagier}
D.~Zagier, \emph{The dilogarithm function}, Frontiers in number theory,
  physics, and geometry. {II}, Springer, Berlin, 2007, pp.~3--65. \MR{2290758}

\end{thebibliography}

\bigskip

\end{document}